\documentclass[a4paper, 11pt]{amsart}

\usepackage[T1]{fontenc}
\usepackage{amssymb}
\usepackage{mathabx}
\usepackage[margin=1in, headheight=14pt, footskip=25pt]{geometry}
\usepackage{fancyhdr}
\usepackage[hidelinks]{hyperref}

\newtheorem{theorem}{Theorem}[section]
\newtheorem{corollary}[theorem]{Corollary}
\newtheorem{lemma}[theorem]{Lemma}
\newtheorem{proposition}[theorem]{Proposition}

\newcommand{\mc}{\mathcal}
\newcommand{\mf}{\mathfrak}
\newcommand{\Adeles}{\mathbb{A}}
\newcommand{\C}{\mathbb{C}}
\newcommand{\Q}{\mathbb{Q}}
\newcommand{\R}{\mathbb{R}}
\newcommand{\Z}{\mathbb{Z}}
\newcommand{\A}{\mc{A}}
\newcommand{\I}{\mc{I}}
\newcommand{\g}{\mf{g}}
\newcommand{\ch}{\mathrm{ch}}
\newcommand{\inj}{\hookrightarrow}

\DeclareMathOperator{\GL}{GL}
\DeclareMathOperator{\PGL}{PGL}
\DeclareMathOperator{\SL}{SL}
\DeclareMathOperator{\SO}{SO}
\DeclareMathOperator{\Sp}{Sp}
\DeclareMathOperator{\SU}{SU}
\DeclareMathOperator{\USp}{USp}
\DeclareMathOperator{\LG}{LG}
\DeclareMathOperator{\Sat}{Sat}
\DeclareMathOperator{\Gr}{Gr}
\DeclareMathOperator{\diag}{diag}
\DeclareMathOperator{\vol}{vol}

\title{The rational cohomology of $\A_4$ and $\A_5$}
\author{Caleb Ji}
\address{Department of Mathematics, University of Michigan, Ann Arbor, MI 48109}
\email{calebji@umich.edu}

\author{Sam Payne}
\address{Department of Mathematics, University of Michigan, Ann Arbor, MI 48109}
\email{sdpayne@umich.edu}

\date{\today}

\begin{document}

\begin{abstract}
We compute the rational cohomology of the moduli space $\A_g$ of principally polarized abelian varieties of dimension $g$, for $g = 4$ and $g = 5$, together with its mixed Hodge structure. In particular, we show that the odd cohomology of $\A_4$ vanishes, $H^{15}(\A_5)$ is the only nonvanishing odd cohomology group of $\A_5$, and $\zeta(5)$ is a period of a Tate twist of $H^{20}(\A_5)$. We use a theorem of Franke relating the cohomology of $\A_g$ to automorphic forms, a classification theorem of Chenevier and Lannes for cuspidal algebraic automorphic representations of conductor~$1$ and low motivic weight, and a transfer theorem of Cai, Friedberg, and Kaplan.
\end{abstract}

\maketitle

\section{Introduction} \label{sec:intro}

The rational cohomology of the moduli space $\A_g$ of principally polarized abelian varieties of dimension $g$ is of fundamental interest from multiple perspectives, including moduli spaces in algebraic geometry, arithmetic groups and locally symmetric spaces, automorphic forms and $(\g, K)$-cohomology, and mixed motives over the integers. It is classical for $g \leq 2$ and was computed by Hain for $g = 3$ \cite{Hain2002}. Here, we compute it for $g = 4$ and $g = 5$, together with its mixed Hodge structure.

Throughout, all cohomology groups are taken with rational coefficients, except where stated otherwise. We write $\Q(-r)$ for the Tate Hodge structure of weight $2r$, and $V(-r)$ for $V \otimes \Q(-r)$. Let $E_3$ denote the mixed Hodge structure in the nonsplit extension
\[
0 \longrightarrow \Q \longrightarrow E_3 \longrightarrow \Q(-3) \longrightarrow 0
\]
given by a nonzero rational multiple of $\zeta(3)$.

\begin{theorem} \label{thm:A4}
The mixed Hodge structures on the cohomology groups of $\A_4$ are
\[
H^k(\A_4) \cong \begin{cases}
\Q(-k/2), & k \in \{0, 2, 4, 8, 10\}, \\
\Q(-3)^{\oplus 2}, & k = 6, \\
E_3(-6), & k = 12, \\
0, & \text{otherwise}.
\end{cases}
\]
\end{theorem}

\noindent In particular, the odd cohomology of $\A_4$ vanishes.

Let $E_{3, 5}$ denote the mixed Hodge structure in an extension
\[
0 \longrightarrow \Q \longrightarrow E_{3, 5} \longrightarrow \Q(-3) \oplus \Q(-5) \longrightarrow 0
\]
whose pullbacks to the two summands are given by nonzero rational multiples of $\zeta(3)$ and $\zeta(5)$, respectively.

\begin{theorem} \label{thm:A5}
The mixed Hodge structures on the cohomology groups of $\A_5$ are
\[
H^k(\A_5) \cong \begin{cases}
\Q(-k/2), & k \in \{0, 2, 4, 16\}, \\
\Q(-k/2)^{\oplus 2}, & k \in \{6, 8, 10, 12, 14\}, \\
\Q(-15), & k = 15, \\
E_3(-9), & k = 18, \\
E_{3, 5}(-10), & k = 20, \\
0, & \text{otherwise}.
\end{cases}
\]
\end{theorem}

\noindent In particular, $H^{15}(\A_5)$ is the only nonvanishing odd cohomology group of $\A_5$, and $\zeta(5)$ is a period of $H^{20}(\A_5)(10)$. The Poincar\'e polynomials of $\A_4$ and $\A_5$ are
\begin{align*}
P(\A_4, t) &= 1 + t^2 + t^4 + 2t^6 + t^8 + t^{10} + 2t^{12}, \\
P(\A_5, t) &= 1 + t^2 + t^4 + 2t^6 + 2t^8 + 2t^{10} + 2t^{12} + 2t^{14} + t^{15} + t^{16} + 2t^{18} + 3t^{20}.
\end{align*}

\medskip

The cohomology of $\A_g$ is supported in degrees less than or equal to $g^2$ \cite{BorelSerre1973}. In degrees less than $g$, it is independent of $g$ and agrees with the polynomial ring $\Q[\lambda_1, \lambda_3, \lambda_5, \ldots]$, where $\lambda_i$ denotes the $i$th Chern class of the Hodge bundle \cite{Borel, Borel1981}. The image of the stable cohomology in $H^*(\A_g)$ is the \emph{tautological ring}. It is isomorphic to the cohomology ring of the Lagrangian Grassmannian $\LG(g - 1, 2g - 2)$, and its Poincar\'e polynomial is $\prod_{i = 1}^{g - 1} (1 + t^{2i})$ \cite{vdg} (see also \cite[Theorem~13]{GKT21}). By Theorems~\ref{thm:A4} and \ref{thm:A5}, the cohomology of $\A_4$ is tautological except in degree $12$, and the cohomology of $\A_5$ is tautological except in degrees $15$, $18$, and $20$.

The cohomology of $\A_g$ is tautological for $g \leq 2$ \cite{LW}. Hain showed that $H^k(\A_3)$ is tautological for $k \neq 6$ and that $H^6(\A_3)$ is an extension of $\Q(-6)$ by $\Q(-3)$ \cite[Theorem~1]{Hain2002}. The class of this extension was determined more recently; $H^6(\A_3)$ is isomorphic to $E_3(-3)$ \cite[Theorem~1.19]{BCGP2024}. For $g = 4$, Hulek and Tommasi showed that $H^k(\A_4)$ vanishes for $k = 1$, $k = 11$, and $k \geq 13$, and that $H^{12}(\A_4)$ has rank two, with weights $12$ and $18$ \cite[Corollary~3]{HulekTommasi2012}. They also asked whether the rest of the cohomology of $\A_4$ is tautological \cite{HulekTommasi2012, HulekTommasi2018}; Theorem~\ref{thm:A4} gives an affirmative answer. Pal and the second author showed that $H^{12}(\A_4) \cong E_3(-6)$ and that Theorem~\ref{thm:A4} is equivalent to the vanishing of the odd cohomology of $\A_4$ \cite{PalPayne2026}. They also conjectured Theorem~\ref{thm:A5} and proved that the conjectured dimension of each graded piece of the weight filtration is a lower bound \cite[Section~6]{PalPayne2026}. These predictions are compatible with Ta\"ibi's computation of the Euler characteristics of $\A_4$ and $\A_5$ as virtual $\ell$-adic Galois representations \cite[Theorem~1]{Taibi2025}. The classes of weight $30$ in $H^{15}(\A_5)$ and $H^{20}(\A_5)$ account for the top-weight cohomology of $\A_5$, which was computed by Brandt, Bruce, Chan, Melo, Moreland, and Wolfe \cite[Theorem~A]{BBCMMW2024}.

\medskip

The essential new ingredient in the proofs of Theorems~\ref{thm:A4} and \ref{thm:A5} is automorphic. Let $\mf{H}$ be the Hecke algebra of compactly supported $\Sp_{2g}(\widehat{\Z})$-biinvariant functions on $\Sp_{2g}(\Adeles_f)$, where $\Adeles_f$ denotes the finite adeles of $\Q$. It acts on $H^*(\A_g; \C)$ by Hecke correspondences, and on $H^0(\A_g; \C)$ through the character that takes each correspondence to its degree. We say that a cohomology class is \emph{Hecke trivial} if $\mf{H}$ acts on it through this character.

\begin{theorem} \label{thm:Hecke-trivial}
For $g \leq 5$, every class in $H^*(\A_g; \C)$ is Hecke trivial.
\end{theorem}

\noindent Our proof uses Franke's theorem that $H^*(\A_g; \C)$ is the $(\g, K)$-cohomology of a space of automorphic forms \cite{Franke1998}, and the decomposition of this space according to cuspidal support \cite{FrankeSchwermer1998}. The summands that contribute to the cohomology of $\A_g$ are indexed by cuspidal automorphic representations of Levi subgroups $\GL_{n_1} \times \cdots \times \GL_{n_r} \times \Sp_{2m}$ that are unramified at every finite prime, and the infinitesimal character of the trivial representation bounds the motivic weights that appear by $2g$. By the classification of Chenevier and Lannes, the trivial representation of $\PGL_1$ is the only cuspidal algebraic automorphic representation of $\PGL_n$ of conductor $1$ and motivic weight less than $11$ \cite[Theorem~9.3.2]{ChenevierLannes2019}. For $g \leq 5$, this applies directly to the general linear factors. For the factor $\Sp_{2m}$, we apply it after transferring to $\GL_{2m + 1}$, using a theorem of Cai, Friedberg, and Kaplan \cite{CaiFriedbergKaplan2024}, and show that $m = 0$. Thus the cohomology of $\A_g$ has the same cuspidal support as the constant functions and is Hecke trivial. See Sections~\ref{sec:infinitesimal} and~\ref{sec:transfer}.

Franke also gave a topological model for the Hecke-trivial cohomology \cite{Franke2008TopologicalModel}. For $\A_g$, it is the invariant subspace $H^*(U_g; \C)^D$, where $U_g$ is the complement of a union of compact symmetric subspaces of the Lagrangian Grassmannian $\LG(g, 2g)$, and $D \cong (\Z/2)^g$ is a group of diagonal matrices; see Section~\ref{sec:eigensystem}. In Section~\ref{sec:computations}, we compute these invariants using a spectral sequence that degenerates at $E_2$. For $g = 4$ and $g = 5$, the resulting Betti numbers are equal to the lower bounds from \cite[Section~6]{PalPayne2026}. Those bounds are obtained separately for each graded piece of the weight filtration, so this also determines the associated graded of the weight filtration.

It remains to determine the extensions in $H^{18}(\A_5)$ and $H^{20}(\A_5)$; the extension in $H^{12}(\A_4)$ was determined in \cite[Proposition~6.2]{PalPayne2026}. Our arguments rely on the mixed Hodge structure on the stable cohomology of the Satake compactification of $\A_g$ \cite{Lee, ChenLooijenga2017}. Looijenga showed that for each $r \geq 1$ this cohomology contains a nonsplit extension of $\Q(-2r - 1)$ by $\Q$ \cite[Theorem~5.1]{Looijenga2017}. Its class is a nonzero rational multiple of $\zeta(2r + 1)$ (see Section~\ref{sec:stable}).

\medskip

\noindent \textbf{Acknowledgments.} SP was supported in part by the National Science Foundation under grant DMS-2542134 and by a Simons Fellowship.

Theorems~\ref{thm:A4} and \ref{thm:A5} were conjectured in \cite{PalPayne2026} without the use of generative AI. We developed the overall strategy of proof using the decomposition into generalized Hecke eigenspaces and Franke's topological model for the Hecke-trivial subspace. In genera four and five, this subspace can be computed by hand. We used the generative AI tool Astra to help fill in the technical details in Sections~\ref{sec:infinitesimal} and \ref{sec:transfer}. In particular, Astra found the crucial reference \cite{CaiFriedbergKaplan2024} for the transfer from $\Sp_{2m}$ to $\GL_{2m + 1}$. The final paper was written by the authors.

\section{Franke's topological model} \label{sec:eigensystem}

In this section, we recall Franke's topological model for the Hecke-trivial cohomology of $\A_g$. Franke's theorem applies to a larger class of arithmetic subgroups of semisimple groups over $\Q$ \cite[Theorem~1.1]{Franke2008TopologicalModel}; we state it only for $\Sp_{2g}(\Z)$.

Let $G = \Sp_{2g}$, with standard maximal compact subgroups $K_f = \Sp_{2g}(\widehat{\Z}) \subset G(\Adeles_f)$ and $K_\infty = U(g) \subset G(\R)$. Then $G(\Q) \cap K_f = \Sp_{2g}(\Z)$, and
\[
H^*(\A_g; \C) = H^*\bigl(G(\Q) \backslash G(\Adeles) / K_\infty K_f; \C\bigr).
\]
Recall that the Hecke algebra $\mf{H}$ of compactly supported $K_f$-biinvariant functions on $G(\Adeles_f)$ acts on $H^*(\A_g; \C)$. Let
\[
\I = \Bigl\{f \in \mf{H} : \int_{G(\Adeles_f)} f(h)\,dh = 0\Bigr\}
\]
be the kernel of the character through which $\mf{H}$ acts on $H^0(\A_g; \C)$. The corresponding generalized eigenspace is
\[
H^*(\A_g; \C)_{\I} = \bigl\{v \in H^*(\A_g; \C) : \I^N v = 0 \text{ for some } N \geq 1\bigr\}.
\]
It is a direct summand of $H^*(\A_g; \C)$ and contains $H^0(\A_g; \C)$.

Let $X_g = \LG(g, 2g)$ be the Lagrangian Grassmannian. It is the compact dual $\USp(2g)/U(g)$ of the symmetric space $G(\R)/K_\infty$. Let $P_0 \subset G$ be the stabilizer of the standard isotropic flag
\[
F_1 \subset \cdots \subset F_g, \qquad F_i = \langle e_1, \ldots, e_i \rangle,
\]
where $e_1, \ldots, e_g, f_1, \ldots, f_g$ is the standard symplectic basis of $\Q^{2g}$. Let $D$ be the group of diagonal matrices in $\Sp_{2g}(\R)$ with entries $\pm 1$. Then $D = K_\infty \cap P_0(\R) \cong (\Z/2)^g$, and $D$ acts on $X_g$ by left multiplication.

The parabolic subgroups of $G$ that contain $P_0$ are the stabilizers $P_S$ of the subflags
\[
F_{d_1} \subset \cdots \subset F_{d_r},
\]
for $S = \{d_1, \ldots, d_r\} \subset \{1, \ldots, g\}$ with $d_1 < \cdots < d_r$. Let $n_j = d_j - d_{j - 1}$ for $1 \leq j \leq r$, with $d_0 = 0$, and let $m = g - d_r$. The Levi quotient of $P_S$ is $L_S \cong \GL_{n_1} \times \cdots \times \GL_{n_r} \times \Sp_{2m}$. Let $M_S \cong \SL_{n_1} \times \cdots \times \SL_{n_r} \times \Sp_{2m}$ be the subgroup of $L_S$ with determinant $1$ on each general linear factor. Let $X_S$ be the compact dual of the symmetric space of $M_S$. The standard block embedding of $M_S$ in $G$ induces a closed embedding of $X_S$ in $X_g$, and
\[
X_S = \frac{\prod_{j = 1}^r \SU(n_j) \times \USp(2m)}{\prod_{j = 1}^r \SO(n_j) \times U(m)} = \prod_{j = 1}^r \SU(n_j)/\SO(n_j) \times \LG(m, 2m).
\]
The action of $D$ preserves each $X_S$. Let
\[
U_g = X_g \smallsetminus \bigcup_{S} X_S,
\]
where the union is over nonempty subsets $S$ of $\{1, \ldots, g\}$.

\begin{theorem} \label{thm: Ag top model}
\cite[Theorem~1.1]{Franke2008TopologicalModel} There is a canonical isomorphism
\[
H^*(\A_g; \C)_{\I} \cong H^*(U_g; \C)^D.
\]
Moreover, $\I$ annihilates $H^*(\A_g; \C)_{\I}$.
\end{theorem}

\noindent In particular, $H^*(\A_g; \C)_{\I}$ is the space of Hecke-trivial classes in $H^*(\A_g; \C)$.

\section{Computations in genera four and five} \label{sec:computations}

In this section, we use Franke's topological model (Theorem~\ref{thm: Ag top model}) to compute the Hecke-trivial cohomology of $\A_4$ and $\A_5$. We first describe a spectral sequence that converges to $H_c^*(U_g)^D$ for all $g$, and then carry out the computations in genera four and five.

\subsection{The resolution and spectral sequence}

Fix $g$, and write $X = X_g$ and $U = U_g$. Let $i_S \colon X_S \inj X$ and $j \colon U \inj X$ be the natural inclusions.
\begin{lemma} \label{lemma: resolution}
The following complex, where the differentials are given by sums of restrictions with alternating signs, is exact, and thus furnishes a resolution of $j_!\Q_U$:
\begin{equation} \label{eq:resolution}
0 \longrightarrow j_!\Q_U \longrightarrow \Q_X \longrightarrow \bigoplus_{|S| = 1} (i_S)_*\Q_{X_S} \longrightarrow \bigoplus_{|S| = 2} (i_S)_*\Q_{X_S} \longrightarrow \cdots.
\end{equation}
\end{lemma}
\begin{proof}
It suffices to show that $X_S = \bigcap_{i \in S} X_{\{i\}}$. Given this equality, the sequence on stalks at $x \notin U$ is the augmented simplicial cochain complex of the simplex on $\{i \mid x \in X_{\{i\}}\}$, which is exact. At a point of $U$, the only nonzero map on stalks is the identity on $\Q$.

To show this equality, first note that $X_S \subseteq \bigcap_{d \in S} X_{\{d\}}$ from the definition of $X_S$. For the reverse containment, take an element $V \in \bigcap_{d \in S} X_{\{d\}}$; then since $V \in X_{\{d_r\}}$, we know that on the first $d_r$ coordinate pairs, $V$ takes the form $\{(z, iQz) : z \in \C^{d_r}\}$ for some unitary symmetric matrix $Q$ of determinant $1$. On the remaining coordinate pairs, $V$ is an arbitrary Lagrangian, consistent with $V$ being in $X_S$. For $j < r$, membership in $X_{\{d_j\}}$ implies that the coordinate projection onto the first $d_j$ pairs preserves $V$. On the graph of $iQ$ this gives $P_jQ = QP_j$, where $P_j$ projects onto the first $d_j$ coordinates of $\C^{d_r}$. Thus $Q$ is block diagonal with blocks $Q_j$ of sizes $d_j - d_{j - 1}$. The successive determinant conditions give $\det Q_j = 1$ for each $j$, so $V \in X_S$.
\end{proof}

\begin{proposition}
There is an $E_1$-spectral sequence
\begin{equation} \label{eqn: spectral sequence}
E_1^{p, q} = \bigoplus_{|S| = p} H^q(X_S; \Q)^D \Longrightarrow H_c^{p + q}(U; \Q)^D.
\end{equation}
\end{proposition}
\begin{proof}
Since $D$ is finite, averaging shows that taking $D$-invariants is exact over $\Q$. Thus this is the $D$-invariant part of the hypercohomology spectral sequence of the resolution \eqref{eq:resolution}.
\end{proof}

There are a few important properties of this spectral sequence which hold for all $g$, the first of which is $E_2$-degeneration.

\begin{proposition}
The spectral sequence \eqref{eqn: spectral sequence} degenerates at $E_2$.
\end{proposition}
\begin{proof}
Write $X_S = K_S/H_S$, where
\[
K_S = \prod_j \SU(n_j) \times \USp(2m) \qquad \text{and} \qquad H_S = \prod_j \SO(n_j) \times U(m).
\]
Since $X_S$ is a compact symmetric space and $K_S$ is connected, each class in $H^q(X_S; \R)$ is represented by a unique $K_S$-invariant differential form. The restriction of such a form to $X_{S'} \subseteq X_S$ is $K_{S'}$-invariant.

Now take any class $v \in E_2^{a, q}$, represented by $u \in E_1^{a, q}$ with $d_1u = 0$. We may pick $\omega$ to be a tuple of $K_S$-invariant differential forms representing $u$. We claim that $\omega$ is a total cocycle; i.e., it is a cocycle under both restriction and the de Rham differential. The alternating sum $\delta \omega$ of the restrictions is invariant and represents $d_1u = 0$. By uniqueness of the invariant representative, $\delta \omega = 0$. Thus $\omega$ is a total cocycle and all higher differentials vanish.
\end{proof}

Write $X_S = Y_S \times \LG(m, 2m)$, where $Y_S = \prod_{j = 1}^r \SU(n_j)/\SO(n_j)$. Let $\lambda_j \in H^{2j}(\LG(g, 2g))$ be the $j$th Chern class of the tautological bundle. The square-free monomials in $\lambda_1, \ldots, \lambda_g$ form a basis \cite[Section~13.4]{AndersonFulton2024}, so the Poincar\'e polynomial is
\[
P(\LG(g, 2g), t) = \prod_{i = 1}^g (1 + t^{2i}).
\]

\begin{lemma} \label{lemma: pure split}
The summands $1 \otimes H^q(\LG(m, 2m))$ in \eqref{eqn: spectral sequence} contribute the ideal $(\lambda_g)$ in column $0$ of the $E_2$-page and zero in every other column.
\end{lemma}
\begin{proof}
The action of $D$ on $\LG(m, 2m)$ factors through the connected group $U(m)$ and hence is trivial on cohomology. By the K\"unneth formula,
\[
H^q(X_S)^D = 1 \otimes H^q(\LG(m, 2m)) \oplus \bigoplus_{i > 0} H^i(Y_S)^D \otimes H^{q - i}(\LG(m, 2m)).
\]
The restriction maps preserve both summands. For $S \subseteq S'$, the projection from $X_{S'}$ to $Y_S$ factors through $Y_{S'}$. On each new $\SU(n)/\SO(n)$ factor the tautological bundle contributes a trivial complex bundle, since the standard representation of $\SO(n)$ on $\C^n$ extends to $\SU(n)$. Thus each $\lambda_j$ restricts to the $j$th Chern class of the tautological bundle on the remaining Lagrangian Grassmannian factor.

For a square-free monomial in the $\lambda_j$, let $k$ be its largest index, with $k = 0$ for the unit. The monomial occurs on $X_S$ precisely when $S \subseteq \{1, \ldots, g - k\}$, and each nonzero restriction takes it to the same monomial. For $k < g$ these copies form the augmented cochain complex of the simplex on $\{1, \ldots, g - k\}$, which is exact. Each monomial $\lambda_g \prod_{j \in J} \lambda_j$, for $J \subseteq \{1, \ldots, g - 1\}$, occurs only in column $0$ and gives a class in bidegree $(0, 2g + 2\sum_{j \in J} j)$. These monomials form a basis of $(\lambda_g)$, since the remaining monomials restrict to a basis on $\LG(g - 1, 2g - 2)$. By degeneration at $E_2$, their contribution to the Poincar\'e polynomial of the abutment is
\[
P((\lambda_g), t) = t^{2g} \prod_{j = 1}^{g - 1} (1 + t^{2j}).\qedhere
\]
\end{proof}

\subsection{Computation for \texorpdfstring{$g = 4$}{g=4}}

We recall the cohomology of the factors $\SU(n)/\SO(n)$ of $Y_S$, and its $D$-invariant part, for $n \leq 4$. Since $\SU(1)/\SO(1)$ is a point, its cohomology is $\Q$ in degree $0$, with trivial $D$-action. We have $\SU(2)/\SO(2) \cong S^2$, whose cohomology is given by $\Q[x_2]/x_2^2$, and whose $D$-invariant cohomology is $\Q$ in degree $0$. Let $\Lambda(x_5)$ denote the $\Q$-alternating algebra on $x_5$. We have $H^*(\SU(3)/\SO(3)) = H^*(\SU(3)/\SO(3))^D = \Lambda(x_5)$. Finally, we have $H^*(\SU(4)/\SO(4)) = \Lambda(x_5) \otimes \Q[e_4]/(e_4^2)$, and $H^*(\SU(4)/\SO(4))^D = \Lambda(x_5)$.

Following \cite[Proposition~7.2]{Franke2008TopologicalModel}, we choose the generators $x_5$ so that under each block diagonal inclusion $\prod_j \SU(n_j)/\SO(n_j) \inj \SU(n)/\SO(n)$, we have
\[
x_5 \longmapsto \sum_{\{j \,:\, n_j \geq 3\}} \operatorname{pr}_j^* x_5.
\]
Furthermore, the diagonal sign matrices $D$ fix the exterior generators and act on the Euler class of each even-dimensional block by the determinant character of that block.

\begin{proposition} \label{prop:U4}
The Poincar\'e polynomial associated to $H^*(U_4)^D$ is
\[
P(H^*(U_4)^D, t) = (1 + t^2)(1 + t^4)(1 + t^6) + t^{12} = 1 + t^2 + t^4 + 2t^6 + t^8 + t^{10} + 2t^{12}.
\]
\end{proposition}
\begin{proof}
We will use the spectral sequence \eqref{eqn: spectral sequence}. On the $E_1$-page, column $0$ is given by $H^*(\LG(4, 8))$, with each of its summands placed in the corresponding degree. Next, we have
\[
E_1^{1, *} = (H^*(\LG(3, 6)))_1 \oplus (H^*(\LG(2, 4)))_2 \oplus (H^*(\LG(1, 2)) \otimes \Lambda(x_5))_3 \oplus \Lambda(x_5)_4,
\]
where the summand with subscript $d_1 \cdots d_r$ is $H^*(X_S)^D$ for $S = \{d_1, \ldots, d_r\}$.

Column $2$ is given by
\[
E_1^{2, *} = (H^*(\LG(2, 4)))_{12} \oplus (H^*(\LG(1, 2)))_{13} \oplus \Lambda(x_5)_{14} \oplus (H^*(\LG(1, 2)))_{23} \oplus \Q_{24} \oplus \Lambda(x_5)_{34}.
\]
Columns $3$ and $4$ are given by
\[
E_1^{3, *} = (H^*(\LG(1, 2)))_{123} \oplus \Q_{124} \oplus \Q_{134} \oplus \Q_{234}, \qquad E_1^{4, *} = \Q_{1234}.
\]
The pure $\LG(m, 2m)$ terms, by Lemma~\ref{lemma: pure split}, give precisely the ideal $(\lambda_4)$ in column $0$ of the $E_2$-page. After splitting these terms off, what remains is only on row $5$ and row $7$.

On row $5$ and columns $0, 1, 2, 3$ we have
\[
0 \longrightarrow \Q x_5 \oplus \Q x_5 \xrightarrow{d_1} \Q x_5 \oplus \Q x_5 \longrightarrow 0,
\]
where the first nonzero term is indexed by $S = \{3\}, \{4\}$ and the second by $S = \{1, 4\}, \{3, 4\}$. The differential $d_1$ is given by $(u, v) \mapsto (v, v - u)$, which is an isomorphism. The only other nonzero odd row is row $7$, which has one factor of $\Q$ given by $x_5 \lambda_1$. This survives to $E_2$. Combining this with $P((\lambda_g), t) = t^{2g} \prod_{j = 1}^{g - 1} (1 + t^{2j})$ gives the Poincar\'e polynomial
\[
P(H_c^*(U_4)^D, t) = t^8(1 + t^2)(1 + t^4)(1 + t^6) + t^8 = 2t^8 + t^{10} + t^{12} + 2t^{14} + t^{16} + t^{18} + t^{20}.
\]

Since $U_4$ is a complex manifold of dimension $10$ on which $D$ acts holomorphically, Poincar\'e duality gives
\[
P(H^*(U_4)^D, t) = (1 + t^2)(1 + t^4)(1 + t^6) + t^{12} = 1 + t^2 + t^4 + 2t^6 + t^8 + t^{10} + 2t^{12}.\qedhere
\]
\end{proof}

\subsection{Computation for \texorpdfstring{$g = 5$}{g=5}}

For $g = 5$, we also use the fact that
\[
H^*(\SU(5)/\SO(5))^D = \Lambda(x_5, x_9).
\]

\begin{proposition} \label{prop:U5}
The Poincar\'e polynomial associated to $H^*(U_5)^D$ is
\begin{align*}
P(H^*(U_5)^D, t) &= (1 + t^2)(1 + t^4)(1 + t^6)(1 + t^8) + t^{15} + t^{18} + 2t^{20} \\
&= 1 + t^2 + t^4 + 2t^6 + 2t^8 + 2t^{10} + 2t^{12} + 2t^{14} + t^{15} + t^{16} + 2t^{18} + 3t^{20}.
\end{align*}
\end{proposition}
\begin{proof}
Again we use the spectral sequence \eqref{eqn: spectral sequence} and split off the pure $\LG(m, 2m)$ terms, which contribute the ideal $(\lambda_5)$ in column $0$. What remains is the following.

On row $5$ and columns $0$ through $4$ we have
\[
0 \longrightarrow (\Q x_5)^3 \xrightarrow{d_1} (\Q x_5)^6 \xrightarrow{d_1} (\Q x_5)^3 \longrightarrow 0.
\]
The terms are supported on $S = \{3\}$, $\{4\}$, $\{5\}$, on $S = \{1, 4\}$, $\{1, 5\}$, $\{2, 5\}$, $\{3, 4\}$, $\{3, 5\}$, $\{4, 5\}$, and on $S = \{1, 2, 5\}$, $\{1, 4, 5\}$, $\{3, 4, 5\}$, respectively. The differential on column $1$ is
\[
d_1(a, b, c) = (b, c, c, b - a, c - a, c - b),
\]
and the differential on column $2$ is
\[
d_1(a, b, c, d, e, f) = (c - b, a - b + f, d - e + f).
\]
The sequence is exact, so row $5$ vanishes on the $E_2$-page.

On row $7$ and columns $0, 1, 2, 3$ we have
\[
0 \longrightarrow \Q x_5 \lambda_1 \oplus \Q x_5 \lambda_1 \xrightarrow{d_1} \Q x_5 \lambda_1 \oplus \Q x_5 \lambda_1 \longrightarrow 0.
\]
As in genus four, the differential $(u, v) \mapsto (v, v - u)$ is an isomorphism.

After splitting off the pure $\LG(m, 2m)$ terms, the only nonzero entries in rows $9$, $11$, and $14$ lie in column $1$, so their generators survive to $E_2$. In row $9$ the generators are $x_5 \lambda_2$ from $S = \{3\}$ and $x_9$ from $S = \{5\}$. In row $11$ the generator is $x_5 \lambda_1 \lambda_2$ from $S = \{3\}$, and in row $14$ it is $x_5x_9$ from $S = \{5\}$.

Adding these contributions gives the Poincar\'e polynomial
\[
P(H_c^*(U_5)^D, t) = t^{10}(1 + t^2)(1 + t^4)(1 + t^6)(1 + t^8) + 2t^{10} + t^{12} + t^{15}.
\]

Since $D$ acts holomorphically on $U_5$, Poincar\'e duality gives
\begin{align*}
P(H^*(U_5)^D, t) &= (1 + t^2)(1 + t^4)(1 + t^6)(1 + t^8) + t^{15} + t^{18} + 2t^{20} \\
&= 1 + t^2 + t^4 + 2t^6 + 2t^8 + 2t^{10} + 2t^{12} + 2t^{14} + t^{15} + t^{16} + 2t^{18} + 3t^{20}.\qedhere
\end{align*}
\end{proof}

\section{Cuspidal support} \label{sec:infinitesimal}

In this section and the next, we prove Theorem~\ref{thm:Hecke-trivial}. Here, we recall the decomposition of the space of automorphic forms according to cuspidal support, and show that every cuspidal datum contributing to $H^*(\A_g; \C)$ is unramified at every finite prime. For $g \leq 5$, we show that the general linear factors of each such datum have rank one.

\subsection{Cuspidal representations and infinitesimal characters} \label{sec:infinitesimal-characters}

Let $G$ be a connected reductive group over $\Q$. An automorphic form $f$ on $G(\Q) \backslash G(\Adeles)$ is cuspidal if, for every proper rational parabolic subgroup $P$ with unipotent radical $N_P$, the constant term
\[
f_P(h) = \int_{N_P(\Q) \backslash N_P(\Adeles)} f(nh)\,dn
\]
vanishes. A cuspidal automorphic representation of $G(\Adeles)$ is an irreducible representation that can be realized in the space of cuspidal automorphic forms.

Let $\g$ be the Lie algebra of $G(\R)$, and let $Z(\g)$ be the center of the universal enveloping algebra of $\g_\C$. The infinitesimal character of an irreducible admissible representation of $G(\R)$ is the character through which $Z(\g)$ acts on it. Let $\mf{h} \subset \g_\C$ be a Cartan subalgebra, with Weyl group $W$. The Harish-Chandra isomorphism
\[
Z(\g) \cong \C[\mf{h}^*]^W
\]
identifies infinitesimal characters with $W$-orbits in $\mf{h}^*$. Under this identification, the infinitesimal character of the trivial representation is the orbit of the half-sum of the positive roots.

For $G = \GL_n$, we take $\mf{h}$ to be the diagonal matrices and identify $\mf{h}^*$ with $\C^n$ by the standard coordinates, with $W$ acting by permutations, so that twisting a representation by $|\det|^s$ translates its infinitesimal character by $(s, \ldots, s)$. In particular, the character $|\cdot|^s$ of $\GL_1(\R)$ has infinitesimal character $s$. For $G = \Sp_{2g}$, we identify $\mf{h}^*$ with $\C^g$ in the same way, with $W$ acting by signed permutations, so that the infinitesimal character of the trivial representation is the orbit of
\[
\rho_g = (g, g - 1, \ldots, 1).
\]
In each case, the \emph{infinitesimal coordinates} of a representation are the entries of a vector whose $W$-orbit is its infinitesimal character. The infinitesimal character and infinitesimal coordinates of an automorphic representation $\pi$ of $G(\Adeles)$ are those of its archimedean component $\pi_\infty$.

Let $P$ be a rational parabolic subgroup of $G$ with Levi subgroup $L$. We take $\mf{h}$ to be contained in the complexification of the Lie algebra of $L(\R)$, so the Weyl group $W_L$ of $L$ is a subgroup of $W$. By \cite[Proposition~8.22]{Knapp1986}, if an irreducible admissible representation of $L(\R)$ has infinitesimal character $W_L \cdot \nu$, for $\nu \in \mf{h}^*$, then $Z(\g)$ acts on its normalized induction from $P(\R)$ to $G(\R)$ through the character corresponding to $W \cdot \nu$. For $G = \GL_n$, the Levi subgroup $L$ is isomorphic to a product of general linear groups, and for $G = \Sp_{2g}$, it is isomorphic to a product of general linear groups and a symplectic group. In each case, such a representation is a tensor product of representations of the factors, and the infinitesimal coordinates of each irreducible subquotient of its normalized induction are obtained by concatenating those of the tensor factors.

\subsection{The Franke--Schwermer decomposition}

We recall Franke's description of $H^*(\A_g; \C)$ in terms of automorphic forms, and its refinement by Franke and Schwermer. These results hold for more general groups and coefficients; we state them only for $\Sp_{2g}$ and cohomology with constant coefficients.

Let $G = \Sp_{2g}$, with $K_f$ and $K_\infty$ as in Section~\ref{sec:eigensystem}. Let $\mc{J} \subset Z(\g)$ be the kernel of the infinitesimal character of the trivial representation, and let $\mc{A}_{\mc{J}}(G)$ be the space of automorphic forms on $G(\Q) \backslash G(\Adeles)$ that are annihilated by a power of $\mc{J}$. We say that such forms have generalized infinitesimal character $W \cdot \rho_g$. By \cite[Theorem~18]{Franke1998}, there is an isomorphism
\[
H^*(\A_g; \C) \cong H^*\bigl(\g, K_\infty; \mc{A}_{\mc{J}}(G)^{K_f}\bigr).
\]
See also \cite[Sections~2.1 and~2.2]{FrankeSchwermer1998}. Franke and Schwermer decomposed $\mc{A}_{\mc{J}}(G)$ according to cuspidal support, as follows.

Let $P$ be a rational parabolic subgroup of $G$, possibly equal to $G$, with unipotent radical $N$ and Levi subgroup $L \cong \GL_{n_1} \times \cdots \times \GL_{n_r} \times \Sp_{2m}$. A \emph{cuspidal datum} is a tuple
\[
\mf{c} = (P, \tau_1, \ldots, \tau_r, \sigma, s),
\]
where $\tau_j$ is a unitary cuspidal automorphic representation of $\GL_{n_j}(\Adeles)$ for $1 \leq j \leq r$, $\sigma$ is a cuspidal automorphic representation of $\Sp_{2m}(\Adeles)$, and $s = (s_1, \ldots, s_r) \in \C^r$. Its inducing representation is the representation
\[
\pi_s = (\tau_1 \otimes |\det|_{\Adeles}^{s_1}) \boxtimes \cdots \boxtimes (\tau_r \otimes |\det|_{\Adeles}^{s_r}) \boxtimes \sigma
\]
of $L(\Adeles)$. Two cuspidal data are associate if their Levi subgroups and inducing representations are conjugate under $G(\Q)$ \cite[Section~1.2]{FrankeSchwermer1998}.

Let $V$ be the space of smooth vectors in the $\pi_0$-isotypic component of the cuspidal spectrum of $L$. Then $\pi_s$ acts on $V$ by right translation twisted by the characters $|\det|_{\Adeles}^{s_j}$. An \emph{inducing section} for $\mf{c}$ is a $K_\infty K_f$-finite function $f_s \colon G(\Adeles) \to V$ such that
\[
f_s(\ell n h) = \delta_P(\ell)^{1/2}\,\pi_s(\ell) f_s(h)
\]
for $\ell \in L(\Adeles)$, $n \in N(\Adeles)$, and $h \in G(\Adeles)$, where $\delta_P$ is the modulus character of $P$. In other words, $f_s$ is a $K_\infty K_f$-finite vector in the normalized induction of $\pi_s$ from $P(\Adeles)$ to $G(\Adeles)$. For $s' \in \C^r$, let $f_{s'}$ be the inducing section for $(P, \tau_1, \ldots, \tau_r, \sigma, s')$ that agrees with $f_s$ on $K_\infty K_f$, and let $F_{s'}(h)$ be the value of the cuspidal automorphic form $f_{s'}(h)$ at the identity. The Eisenstein series
\[
E(h, f_{s'}) = \sum_{\gamma \in P(\Q) \backslash G(\Q)} F_{s'}(\gamma h)
\]
converges absolutely when the real part of $s'$ lies in a translate of an open cone in $\R^r$, and extends to a meromorphic function of $s'$. There is a nonzero polynomial $q$ on $\C^r$ such that $q(s') E(h, f_{s'})$ is holomorphic near $s' = s$, for every inducing section. The coefficients of its Taylor expansion at $s' = s$ are the \emph{Laurent coefficients} of the Eisenstein series induced from $\mf{c}$. Their span $\mc{A}_{\mc{J}, \mf{c}}(G)$, over all inducing sections, does not depend on the choice of $q$ \cite[Section~1.3]{FrankeSchwermer1998}.

\begin{theorem} \label{thm:cuspidal-support}
\cite[Section~1.1 and Theorems~1.4 and~2.3]{FrankeSchwermer1998} The space $\mc{A}_{\mc{J}}(G)$ decomposes as a direct sum of $(\g, K_\infty, G(\Adeles_f))$-modules
\[
\mc{A}_{\mc{J}}(G) = \bigoplus_{\mf{c}} \mc{A}_{\mc{J}, \mf{c}}(G),
\]
where the sum is over classes of associate cuspidal data for which the infinitesimal character of $\pi_s$ is contained in $W \cdot \rho_g$. This induces a decomposition of $\mf{H}$-modules
\[
H^*(\A_g; \C) \cong \bigoplus_{\mf{c}} H^*\bigl(\g, K_\infty; \mc{A}_{\mc{J}, \mf{c}}(G)^{K_f}\bigr).
\]
\end{theorem}

\noindent We say that a cuspidal datum $\mf{c}$ \emph{contributes} to $H^*(\A_g; \C)$ if $H^*\bigl(\g, K_\infty; \mc{A}_{\mc{J}, \mf{c}}(G)^{K_f}\bigr)$ is nonzero.

\subsection{Unramifiedness of cuspidal data}

Since $K_f$ is the product of the groups $G(\Z_p)$, every automorphic form in $\mc{A}_{\mc{J}}(G)^{K_f}$ is fixed by $G(\Z_p)$ for every finite prime $p$. Recall that an irreducible representation of $\GL_n(\Adeles)$ or $\Sp_{2m}(\Adeles)$ is unramified at a finite prime $p$ if its local component at $p$ has a nonzero vector fixed by $\GL_n(\Z_p)$ or $\Sp_{2m}(\Z_p)$, respectively.

\begin{lemma} \label{lemma: unramified}
If a cuspidal datum $\mf{c}$ contributes to $H^*(\A_g; \C)$, then its factors $\tau_1, \ldots, \tau_r$ and $\sigma$ are unramified at every finite prime.
\end{lemma}
\begin{proof}
Every rational parabolic subgroup of $G$ is conjugate under $G(\Q)$ to one that contains the parabolic subgroup $P_0$ of Section~\ref{sec:eigensystem}. Replacing $\mf{c}$ by an associate cuspidal datum, we may therefore assume that $P$ contains $P_0$ and that $L$ is the image of the standard block embedding of $\GL_{n_1} \times \cdots \times \GL_{n_r} \times \Sp_{2m}$ in $G$.

Fix a finite prime $p$. The summand indexed by $\mf{c}$ contains a nonzero automorphic form fixed by $K_f = \prod_q G(\Z_q)$. By definition, this form is a linear combination of Laurent coefficients of Eisenstein series induced from $\mf{c}$. Averaging over $K_p = G(\Z_p)$ fixes the form and carries each Laurent coefficient to the corresponding coefficient for the averaged inducing section. Hence some $K_p$-fixed inducing section is nonzero.

Let $f_s$ be a nonzero inducing section that is fixed by $K_p$. Since $G(\Q_p) = P(\Q_p)K_p$, there is $h \in G(\Adeles)$ with trivial component at $p$ such that $f_s(h) \neq 0$. For $\ell \in L(\Z_p)$, we have
\[
\pi_s(\ell) f_s(h) = f_s(\ell h) = f_s(h \ell) = f_s(h),
\]
since $\delta_P$ is trivial on $L(\Z_p)$, $\ell$ commutes with $h$, and $L(\Z_p)$ is contained in $K_p$. Thus the local component of $\pi_s$ at $p$ has a nonzero vector fixed by $L(\Z_p)$. Since $|\det|_p$ is trivial on $\GL_{n_j}(\Z_p)$, each of $\tau_1, \ldots, \tau_r$ and $\sigma$ is unramified at $p$.
\end{proof}

\subsection{The infinitesimal character of a cuspidal datum}

Let $\mf{c} = (P, \tau_1, \ldots, \tau_r, \sigma, s)$ be a cuspidal datum with Levi subgroup $L$. If $\tau_{j, \infty}$ has infinitesimal coordinates $(u_{j1}, \ldots, u_{jn_j}),$ then $\tau_{j, \infty} \otimes |\det|^{s_j}$ has infinitesimal coordinates
\[
B_j = (u_{j1} + s_j, \ldots, u_{jn_j} + s_j).
\]
Let $(a_1, \ldots, a_m)$ be the infinitesimal coordinates of $\sigma_\infty$. The infinitesimal character of the inducing representation $\pi_s$ is then the $W_L$-orbit of
\[
\nu = (B_1, \ldots, B_r, a_1, \ldots, a_m).
\]

\begin{lemma} \label{lem:parameter}
If $\mf{c}$ contributes to $H^*(\A_g; \C)$, then $(B_1, \ldots, B_r, a_1, \ldots, a_m)$ is a signed permutation of $(g, g - 1, \ldots, 1)$. In particular, the entries of each $B_j$ are integers that differ by at most $2g - 1$, and $|a_1|, \ldots, |a_m|$ are distinct integers between $1$ and $g$.
\end{lemma}
\begin{proof}
By definition, $\mc{A}_{\mc{J}, \mf{c}}(G)$ is spanned by Laurent coefficients of Eisenstein series induced from $\mf{c}$. As in Section~\ref{sec:infinitesimal-characters}, these have generalized infinitesimal character $W \cdot \nu$. Since $\mf{c}$ contributes to $H^*(\A_g; \C)$, this is the infinitesimal character $W \cdot \rho_g$ of the trivial representation; see \cite[Section~1.2]{FrankeSchwermer1998}. Thus $\nu = w \rho_g$ for some signed permutation $w \in W$. The entries of $\nu$ are therefore integers whose absolute values are $1, \ldots, g$, in some order. Any two of them differ by at most $g + (g - 1) = 2g - 1$.
\end{proof}

\subsection{Algebraic representations of low motivic weight}

We identify cuspidal automorphic representations of $\PGL_n(\Adeles)$ with those of $\GL_n(\Adeles)$ having trivial central character. Such a representation is \emph{algebraic} if its infinitesimal coordinates at infinity lie in $\frac{1}{2}\Z$ and have integral differences. If these coordinates are $b_1 \geq \cdots \geq b_n$, its \emph{motivic weight} is $b_1 - b_n$ \cite[Section~1.5]{ChenevierLannes2019}.

We use the following consequence of \cite[Theorem~9.3.2]{ChenevierLannes2019}.
\begin{theorem} \label{thm: CL}
If an algebraic cuspidal automorphic representation $\pi$ of $\PGL_n(\Adeles)$ is unramified at every finite prime and has motivic weight less than $11$, then $n = 1$ and $\pi$ is trivial.
\end{theorem}

By Lemma~\ref{lemma: unramified}, each general linear factor of a cuspidal datum contributing to $H^*(\A_g; \C)$ is unramified at every finite prime. To apply Theorem~\ref{thm: CL}, we twist each factor to make its central character trivial.

\begin{lemma} \label{lem:level-one-norm-character}
Let $\pi$ be a cuspidal automorphic representation of $\GL_n(\Adeles)$ whose infinitesimal coordinates $(b_1, \ldots, b_n)$ have integral differences and differ by at most $10$. If $\pi$ is unramified at every finite prime, then $n = 1$ and $\pi$ is a power of the absolute value.
\end{lemma}
\begin{proof}
Let $s = (b_1 + \cdots + b_n)/n$. Since the central character of $\pi$ is unramified at every finite prime, it is determined by its restriction to the positive real scalars, where it is $x \mapsto x^{ns}$. The twist $\pi' = \pi \otimes |\det|_{\Adeles}^{-s}$ is still cuspidal and unramified at every finite prime. Its central character is trivial, so $\pi'$ is unitary.

The infinitesimal coordinates $c_i = b_i - s$ of $\pi'$ have integral differences and sum to zero, so they are real. Unitarity then implies that their multiset is invariant under negation. Thus $2c_i$ is the difference of two coordinates and lies in $\Z$ for each $i$. It follows that $\pi'$ is algebraic, with motivic weight equal to the largest difference between two of the $b_i$. This weight is at most $10$, so Theorem~\ref{thm: CL} gives $n = 1$ and $\pi' = 1$. Hence $\pi$ is the character $|\cdot|_{\Adeles}^s$.
\end{proof}

\begin{corollary} \label{cor:rank-one}
Let $\mf{c} = (P, \tau_1, \ldots, \tau_r, \sigma, s)$ be a cuspidal datum that contributes to $H^*(\A_g; \C)$. If $g \leq 5$, then $n_j = 1$ and $\tau_j \otimes |\det|_{\Adeles}^{s_j}$ is a power of the absolute value, for $1 \leq j \leq r$.
\end{corollary}
\begin{proof}
By Lemma~\ref{lemma: unramified}, $\tau_j$ is unramified at every finite prime, and hence so is $\tau_j \otimes |\det|_{\Adeles}^{s_j}$. By Lemma~\ref{lem:parameter}, its infinitesimal coordinates are integers that differ by at most $2g - 1 \leq 9$. The corollary then follows from Lemma~\ref{lem:level-one-norm-character}.
\end{proof}

\section{Transfer to the general linear group} \label{sec:transfer}

In this section, we complete the proof of Theorem~\ref{thm:Hecke-trivial}. For $g \leq 5$, we show that $m = 0$ for every cuspidal datum $\mf{c} = (P, \tau_1, \ldots, \tau_r, \sigma, s)$ that contributes to $H^*(\A_g; \C)$. Fix such a datum, and let $H = \Sp_{2m}$, so $\sigma$ is a cuspidal automorphic representation of $H(\Adeles)$.

\subsection{Satake parameters}

Let $p$ be a finite prime, let $K_p = H(\Z_p)$, and let $\mc{H}_p$ be the spherical Hecke algebra of compactly supported $K_p$-biinvariant functions on $H(\Q_p)$. By Lemma~\ref{lemma: unramified}, $\sigma$ is unramified at $p$, so $\sigma_p^{K_p}$ is nonzero. It is an irreducible $\mc{H}_p$-module. Since $\mc{H}_p$ is commutative, $\sigma_p^{K_p}$ is one-dimensional, and $\mc{H}_p$ acts on it through a character $\lambda_p \colon \mc{H}_p \to \C$. The Satake isomorphism
\[
\mc{H}_p \cong \C[z_1^{\pm 1}, \ldots, z_m^{\pm 1}]^{W_H}
\]
identifies characters of $\mc{H}_p$ with $W_H$-orbits in $(\C^ \times )^m$, where the Weyl group $W_H$ of $H$ acts by permuting and inverting the coordinates. Let $(\alpha_1, \ldots, \alpha_m)$ be a point in the orbit corresponding to $\lambda_p$. The Satake parameter of $\sigma_p$ is the conjugacy class of the diagonal matrix
\[
\diag(\alpha_1, \ldots, \alpha_m, 1, \alpha_m^{-1}, \ldots, \alpha_1^{-1})
\]
in the dual group $\SO_{2m + 1}(\C)$ of $H$. The Satake parameter of an irreducible representation of $\GL_n(\Q_p)$ with a nonzero vector fixed by $\GL_n(\Z_p)$ is defined similarly, and is a semisimple conjugacy class in $\GL_n(\C)$.

\subsection{A theorem of Cai, Friedberg, and Kaplan}

We will use the following transfer result.
\begin{theorem} \label{thm: CFK}
Let $m \geq 1$ and let $\sigma$ be an irreducible cuspidal automorphic representation of $\Sp_{2m}(\Adeles)$ that is unramified at every finite prime. For each finite prime $q$, there is an irreducible automorphic representation $\Pi$ of $\GL_{2m + 1}(\Adeles)$ that is unramified at every finite prime $p \neq q$. At each such prime, the standard inclusion $\SO_{2m + 1}(\C) \inj \GL_{2m + 1}(\C)$ sends the Satake parameter of $\sigma_p$ to that of $\Pi_p$. Composing the Langlands parameter of $\sigma_\infty$ with this inclusion gives the Langlands parameter of $\Pi_\infty$.
\end{theorem}
This is the construction in \cite[proof of Theorem~0.1 and Remark~4.9]{CaiFriedbergKaplan2024} with $\{q\}$ as the exceptional set of finite primes.

\subsection{The symplectic factor}

We first show that every automorphic form in $\sigma$ is constant. This holds for $m = 0$ since $H$ is trivial. To prove it for $m \geq 1$, we use Lemma~\ref{lem:parameter} to choose infinitesimal coordinates $(a_1, \ldots, a_m)$ of $\sigma$ that are integers with $1 \leq a_1 < \cdots < a_m \leq g$. By Lemma~\ref{lemma: unramified}, $\sigma$ is unramified at every finite prime. For each finite prime $q$, choose a transfer $\Pi^{(q)}$ of $\sigma$ to $\GL_{2m + 1}(\Adeles)$ as in Theorem~\ref{thm: CFK}.

Let $\eta_1, \ldots, \eta_t$ be the cuspidal support of $\Pi^{(q)}$, where each $\eta_i$ is a cuspidal automorphic representation of $\GL_{d_i}(\Adeles)$. By a theorem of Langlands \cite[Proposition~2]{Langlands1979}, $\Pi^{(q)}$ is a subquotient of the normalized induction of $\eta_1 \boxtimes \cdots \boxtimes \eta_t$ from a parabolic subgroup of $\GL_{2m + 1}$ with Levi subgroup $\GL_{d_1} \times \cdots \times \GL_{d_t}$. For $p \neq q$, the local induction $I_p$ has the unramified subquotient $\Pi_p^{(q)}$. Exactness of $\GL_{2m + 1}(\Z_p)$-invariants gives $I_p^{\GL_{2m + 1}(\Z_p)} \neq 0$, so each $\eta_{i, p}$ is unramified by the Iwasawa decomposition. Choose a second finite prime $q' \neq q$. The cuspidal support of $\Pi^{(q')}$ is unramified at $q$, and the two transfers have the same Satake parameters outside $\{q, q'\}$. By the theorem of Jacquet and Shalika \cite[Theorem~4.4]{JacquetShalika1981II}, the two lists of cuspidal representations agree up to permutation. Thus each $\eta_i$ is unramified at every finite prime.

As in Section~\ref{sec:infinitesimal-characters}, the infinitesimal coordinates of $\Pi^{(q)}$ are obtained by concatenating those of $\eta_1, \ldots, \eta_t$. The infinitesimal character of an irreducible admissible representation is determined by its Langlands parameter, and the standard representation of $\SO_{2m + 1}(\C)$ has weights $0, \pm \epsilon_1, \ldots, \pm \epsilon_m$. By Theorem~\ref{thm: CFK}, the infinitesimal coordinates of $\Pi^{(q)}$ are $0, \pm a_1, \ldots, \pm a_m$, in some order. For each $i$, the infinitesimal coordinates of $\eta_i$ are therefore integers that differ by at most $2g \leq 10$. By Lemma~\ref{lem:level-one-norm-character}, $d_i = 1$ and $\eta_i = |\cdot|_{\Adeles}^{e_i}$, where the integer $e_i$ is the infinitesimal coordinate of $\eta_i$.

Thus $t = 2m + 1$, and $e_1, \ldots, e_t$ are the integers $0, \pm a_1, \ldots, \pm a_m$, in some order. For each finite prime $p$, choose $q \neq p$. Since $|p|_p = p^{-1}$, the Satake parameter of $\Pi^{(q)}_p$ is the conjugacy class of $\diag(p^{-e_1}, \ldots, p^{-e_t})$. By Theorem~\ref{thm: CFK}, the Satake parameter of $\sigma_p$ is therefore the conjugacy class of $\diag(p^{a_1}, \ldots, p^{a_m}, 1, p^{-a_m}, \ldots, p^{-a_1})$. We next show that $a_i = i$ for $1 \leq i \leq m$.

Since $\sigma$ is cuspidal and $\Sp_{2m}$ is semisimple, $\sigma_p$ is unitary. Let $v$ be a unit vector in $\sigma_p^{K_p}$, and let $\phi$ be a nonnegative function in $\mc{H}_p$. Then
\[
|\lambda_p(\phi)| = \left\|\int_{H(\Q_p)} \phi(h) \sigma_p(h) v\,dh\right\| \leq \int_{H(\Q_p)} \phi(h)\|\sigma_p(h)v\|\,dh = \int_{H(\Q_p)} \phi(h)\,dh.
\]
The integral on the right is the value at $\phi$ of the character through which $\mc{H}_p$ acts on the trivial representation of $H(\Q_p)$. Take $\phi$ to be the characteristic function of $K_p \mu(p) K_p$ for the cocharacter $\mu = (1, 0, \ldots, 0)$. Since $0$ is the only dominant weight strictly below $\mu$, the normalized Satake transform of $\phi$ is a positive multiple of the standard character of the dual group plus a constant \cite[(3.9)]{Gross1998Satake}. Comparing the eigenvalues on $\sigma_p$ and on the trivial representation gives
\[
\sum_{i = 1}^m (p^{a_i} + p^{-a_i}) \leq \sum_{i = 1}^m (p^i + p^{-i}).
\]
Since $a_i \geq i$ for each $i$ and $x \mapsto p^x + p^{-x}$ is strictly increasing for $x > 0$, the two sums agree term by term. Thus $a_i = i$ for every $i$, and $\sigma_p$ has the Satake parameter of the trivial representation. Hence $\sigma_p$ is trivial.

Fix a finite prime $p$ and let $f$ be a nonzero automorphic form in $\sigma$. Since $f$ is invariant under the right $H(\Q_p)$-action, it descends to a continuous function on $H(\Adeles^{(p)})$, where $\Adeles^{(p)}$ denotes the adeles away from $p$. The descended function is invariant under left translation by the image of $H(\Q)$, which is dense by strong approximation. Thus $f$ is constant.

The constant term of $f$ along any rational parabolic subgroup of $H$ with unipotent radical $U$ is $f(1) \vol(U(\Q) \backslash U(\Adeles)) \neq 0$. Since $f$ is cuspidal, $H$ has no proper rational parabolic subgroup, and therefore has $\Q$-rank zero. For the split group $H = \Sp_{2m}$, this rank is $m$, so $m = 0$.

\begin{proof}[Proof of Theorem~\ref{thm:Hecke-trivial}]
Let $g \leq 5$, and let $\mf{c} = (P, \tau_1, \ldots, \tau_r, \sigma, s)$ be a cuspidal datum that contributes to $H^*(\A_g; \C)$. We have seen that $m = 0$. By Corollary~\ref{cor:rank-one}, $n_j = 1$ and $\tau_j \otimes |\det|_{\Adeles}^{s_j}$ is a power of the absolute value for each $j$. Thus $L \cong \GL_1^g$, and the inducing representation is
\[
\pi_s = |\cdot|_{\Adeles}^{b_1} \boxtimes \cdots \boxtimes |\cdot|_{\Adeles}^{b_g}.
\]
By Lemma~\ref{lem:parameter}, $(b_1, \ldots, b_g)$ is a signed permutation of $(g, g - 1, \ldots, 1)$.

Let $p$ be a finite prime. By \cite[Section~3.2 and the proof of Proposition~3.3]{FrankeSchwermer1998}, the spherical Hecke algebra of $G(\Q_p)$ acts on the $G(\Z_p)$-fixed vectors in the normalized induction of $\pi_{s, p}$ through a character that depends only on the orbit of $(b_1, \ldots, b_g)$ under signed permutations. The trivial representation of $G(\Q_p)$ is a subquotient of the normalized induction of \mbox{$|\cdot|_p^{g} \boxtimes \cdots \boxtimes |\cdot|_p^{1}$}, so this is the character through which the spherical Hecke algebra acts on the trivial representation. By \cite[Proposition~3.3]{FrankeSchwermer1998}, every automorphic form in $\mc{A}_{\mc{J}, \mf{c}}(G)^{K_f}$ is annihilated by a power of the kernel of this character.

The space $H^*\bigl(\g, K_\infty; \mc{A}_{\mc{J}, \mf{c}}(G)^{K_f}\bigr)$ is finite-dimensional, so each of these kernels acts nilpotently on it. Since $\mf{H}$ is the restricted tensor product of the spherical Hecke algebras of the groups $G(\Q_p)$, these kernels, one for each finite prime $p$, generate $\I$. Thus this space is contained in $H^*(\A_g; \C)_{\I}$. Theorem~\ref{thm:cuspidal-support} then gives $H^*(\A_g; \C) = H^*(\A_g; \C)_{\I}$. By Theorem~\ref{thm: Ag top model}, $\I$ annihilates $H^*(\A_g; \C)_{\I}$, so every class in $H^*(\A_g; \C)$ is Hecke trivial.
\end{proof}

\section{Mixed Hodge structures} \label{sec:MHS}

In this section, we determine the mixed Hodge structures on the cohomology groups of $\A_4$ and $\A_5$, completing the proofs of Theorems~\ref{thm:A4} and \ref{thm:A5}.

By Theorems~\ref{thm:Hecke-trivial} and \ref{thm: Ag top model}, $H^*(\A_g; \C)$ is isomorphic to $H^*(U_g; \C)^D$ for $g \leq 5$. Propositions~\ref{prop:U4} and \ref{prop:U5} then give the Poincar\'e polynomials
\begin{equation} \label{eq:Poincare}
P(\A_4, t) = \prod_{i = 1}^{3} (1 + t^{2i}) + t^{12} \quad \text{and} \quad P(\A_5, t) = \prod_{i = 1}^{4} (1 + t^{2i}) + t^{15} + t^{18} + 2t^{20}.
\end{equation}
In each case, the product is the Poincar\'e polynomial of the tautological ring. Each nonzero tautological class in $H^k(\A_g)$ spans a copy of $\Q(-k/2)$.

\begin{proof}[Proof of Theorem~\ref{thm:A4}]
By \eqref{eq:Poincare}, the cohomology of $\A_4$ is tautological except in degree $12$, and $H^{12}(\A_4)$ has rank two. Thus $H^k(\A_4)$ is a direct sum of copies of $\Q(-k/2)$ for $k \neq 12$, with ranks as stated. Moreover, $H^{12}(\A_4) \cong E_3(-6)$ \cite[Proposition~6.2]{PalPayne2026}.
\end{proof}

Similarly, \eqref{eq:Poincare} shows that the cohomology of $\A_5$ is tautological except in degrees $15$, $18$, and $20$. The Betti numbers in these degrees are equal to the lower bounds in \cite[Section~6.2]{PalPayne2026}, which are obtained separately for each graded piece of the weight filtration. Hence $H^{15}(\A_5)$ has weight $30$, $H^{18}(\A_5)$ has weights $18$ and $24$, and $H^{20}(\A_5)$ has weights $20$, $26$, and $30$. Each of the corresponding graded pieces of the weight filtration has rank one. In particular, we have $H^{15}(\A_5) \cong \Q(-15)$.

It remains to determine the extensions in $H^{18}(\A_5)$ and $H^{20}(\A_5)$. By Poincar\'e duality,
\[
H^k(\A_5) \cong H_c^{30 - k}(\A_5)^\vee(-15).
\]
We determine the mixed Hodge structures on $H_c^{10}(\A_5)$ and $H_c^{12}(\A_5)$ using the Satake compactification and its stable cohomology, as in the proof of \cite[Theorem~1.19]{BCGP2024}.

\subsection{The Satake compactification and Goresky--Pardon lifts}

Let $\A_g^{\Sat}$ denote the Satake, or Baily--Borel, compactification of $\A_g$. It has a natural stratification
\[
\A_g^{\Sat} = \A_g \sqcup \A_{g - 1} \sqcup \cdots \sqcup \A_0,
\]
in which the closure of $\A_j$ is $\A_j^{\Sat}$. This induces a spectral sequence of mixed Hodge structures
\begin{equation} \label{eq:Satake-ss}
E_1^{j, k} = H_c^{j + k}(\A_j) \Longrightarrow H^{j + k}(\A_g^{\Sat}),
\end{equation}
for $0 \leq j \leq g$, with $E_1^{j, k} = 0$ otherwise. The corresponding filtration on $H^*(\A_g^{\Sat})$ is by the kernels of the restriction maps to $H^*(\A_j^{\Sat})$.

Goresky and Pardon constructed canonical lifts of the Chern classes of automorphic vector bundles to the cohomology of Baily--Borel compactifications, with complex coefficients \cite{GoreskyPardon2002}. Their construction applies to the quotient of a Hermitian symmetric domain by a neat arithmetic group. Let $\A_{g, \Gamma} \to \A_g$ be the finite cover associated to a neat normal subgroup $\Gamma \subset \Sp_{2g}(\Z)$ of finite index, with Baily--Borel compactification $\A_{g, \Gamma}^{\Sat}$. The lifts of the Chern classes of the Hodge bundle on $\A_{g, \Gamma}$ are canonical, and hence invariant under $\Sp_{2g}(\Z) / \Gamma$, so they descend to classes $\tilde \lambda_i \in H^{2i}(\A_g^{\Sat}; \C)$, independent of the choice of $\Gamma$.

Each of these lifts is represented by a closed controlled differential form on $\A_{g, \Gamma}^{\Sat}$, i.e., a collection of closed differential forms on the strata that satisfy a compatibility condition near each boundary stratum \cite[Section~4]{GoreskyPardon2002}. The form on each stratum is the $i$th Chern form of a connection on an automorphic vector bundle \cite[Theorem~11.8]{GoreskyPardon2002}. On the open stratum, this vector bundle is the Hodge bundle, and hence $\tilde \lambda_i$ restricts to $\lambda_i$ on $\A_g$. Moreover, by \cite[Theorem~13.2]{GoreskyPardon2002}, the pullback of $\tilde \lambda_i$ to any smooth toroidal compactification of $\A_{g, \Gamma}$ is the $i$th Chern class of Mumford's canonical extension of the Hodge bundle \cite{Mumford1977}.

\begin{lemma} \label{lem:boundary}
For $j \leq g$, the restriction of $\tilde \lambda_i \in H^{2i}(\A_g^{\Sat}; \C)$ to $\A_j^{\Sat}$ is the Goresky--Pardon lift of $\lambda_i \in H^{2i}(\A_j)$. In particular, it vanishes for $i > j$.
\end{lemma}
\begin{proof}
Let $Y$ be a stratum of $\A_{g, \Gamma}^{\Sat}$ lying over $\A_j$. The natural map from its closure $\overline{Y}$ to $\A_j^{\Sat}$ is finite and surjective, so because $\A_j^{\Sat}$ is normal, we may prove the lemma after pulling back to $\overline{Y}$. The pullback of $\tilde \lambda_i$ to $\overline{Y}$ is the lift of the $i$th Chern class of an automorphic vector bundle on $Y$ \cite[Corollary~11.9]{GoreskyPardon2002}; see also \cite[Corollary-Definition~3.3]{Looijenga2017}. This vector bundle is associated to the restriction of the standard representation of $U(g)$ to $U(j)$, which is the direct sum of the standard representation of $U(j)$ and a trivial representation of dimension $g - j$.

The connections on the strata of $\overline{Y}$ are constructed from Nomizu connections by parabolic induction and patching with a partition of unity \cite[Definition~11.2]{GoreskyPardon2002}. Each step is compatible with direct sums of representations, and gives the trivial connection for a trivial representation. For parabolic induction, this is because the canonical extension in \cite[Proposition~8.2]{GoreskyPardon2002} is defined through the complexification of the representation. Thus the Chern forms on the strata of $\overline{Y}$ agree with those for the Hodge bundle on $Y$. In particular, they vanish for $i > j$.
\end{proof}

\subsection{Stable cohomology of the Satake compactification} \label{sec:stable}

Restriction to the boundary induces an isomorphism from $H^k(\A_{g + 1}^{\Sat})$ to $H^k(\A_g^{\Sat})$ for $k < g$ \cite[Lemma~1.1]{ChenLooijenga2017}. Let $H^*(\A_\infty^{\Sat})$ denote the resulting stable cohomology ring, and let $H^*(\A_\infty)$ denote the stable cohomology ring of $\A_g$. By Lemma~\ref{lem:boundary}, the Goresky--Pardon lifts are compatible with restriction to the boundary, and hence give classes $\tilde \lambda_i \in H^{2i}(\A_\infty^{\Sat}; \C)$ that restrict to $\lambda_i \in H^{2i}(\A_\infty)$.

The product morphisms $\A_g \times \A_h \to \A_{g + h}$ extend to morphisms $\A_g^{\Sat} \times \A_h^{\Sat} \to \A_{g + h}^{\Sat}$ that are compatible with the inclusions $\A_g^{\Sat} \subset \A_{g + 1}^{\Sat}$. They make $H^*(\A_\infty)$ and $H^*(\A_\infty^{\Sat})$ into Hopf algebras in the category of mixed Hodge structures, and restriction from $\A_g^{\Sat}$ to $\A_g$ induces a morphism of Hopf algebras \cite[Section~1]{ChenLooijenga2017}. For any $x \in H^*(\A_\infty^{\Sat})$ and any $g$ and $h$, the pullback of the restriction of $x$ under $\A_g^{\Sat} \times \A_h^{\Sat} \to \A_{g + h}^{\Sat}$ is therefore the restriction of the coproduct of $x$. Recall that $H^*(\A_\infty)$ is the polynomial ring generated by the odd components $\ch_{2r + 1} \in H^{4r + 2}(\A_\infty)$ of the Chern character of the Hodge bundle, for $r \geq 0$, and that these classes are primitive \cite{Borel}.

Charney and Lee showed that $H^*(\A_\infty^{\Sat})$ is a polynomial ring generated by its subspace of primitive classes \cite{Lee}, and Chen and Looijenga determined the mixed Hodge structure on this subspace \cite[Theorem~1.2 and Remark~1.3]{ChenLooijenga2017}. Let $P^k \subset H^k(\A_\infty^{\Sat})$ denote the subspace of primitive classes. It is nonzero only for $k = 4r + 2$ with $r \geq 0$. The subspace $P^2$ is spanned by a class, again denoted $\lambda_1$, that restricts to $\lambda_1$ on each $\A_g$. It is the class of an ample $\Q$-line bundle on $\A_g^{\Sat}$ for $g \geq 3$, and hence it restricts to an ample class on $\A_g^{\Sat}$ for every $g$. For $r \geq 1$, there is an exact sequence of mixed Hodge structures
\[
0 \longrightarrow \Q \longrightarrow P^{4r + 2} \longrightarrow \Q(-2r - 1) \longrightarrow 0,
\]
in which the subspace $\Q$ is spanned by a class $y_r$ that restricts to zero on each $\A_g$, and restriction maps the quotient isomorphically onto the span of $\ch_{2r + 1}$. Looijenga identified the class of this extension in $\C/\Q(2r + 1)$ with a nonzero rational multiple of the Beilinson regulator of a generator of $K_{4r + 1}(\Z)_{\Q}$ \cite[Theorem~5.1]{Looijenga2017}. Thus the class is given by a nonzero rational multiple of $\zeta(2r + 1)$ (see also \cite[Section~2.4, after (14)]{Dupont2018}). Let $E_5$ denote the mixed Hodge structure in the nonsplit extension of $\Q(-5)$ by $\Q$ given by a nonzero rational multiple of $\zeta(5)$. Then $P^6 \cong E_3$ and $P^{10} \cong E_5$.

In degree $10$, we have a decomposition of mixed Hodge structures
\begin{equation} \label{eq:stable-ten}
H^{10}(\A_\infty^{\Sat}) = \Q \cdot \lambda_1^5 \oplus \lambda_1^2 \cdot P^6 \oplus P^{10} \cong \Q(-5) \oplus E_3(-2) \oplus E_5.
\end{equation}
The restriction map from $H^{10}(\A_\infty^{\Sat})$ to $H^{10}(\A_\infty)$ is surjective, and its kernel is $W_4 H^{10}(\A_\infty^{\Sat})$, which is spanned by $y_2$ and $\lambda_1^2 y_1$.

\begin{lemma} \label{lem:weight-zero}
The class $y_1$ restricts to a nonzero class on $\A_3^{\Sat}$, and $y_2$ restricts to a nonzero class on $\A_5^{\Sat}$.
\end{lemma}
\begin{proof}
Let $r \in \{1, 2\}$, and choose $h > 4r + 2$, so that $H^{4r + 2}(\A_h^{\Sat})$ is stable. By \eqref{eq:Satake-ss}, the kernel of the restriction map from $H^{4r + 2}(\A_h^{\Sat})$ to $H^{4r + 2}(\A_{2r + 1}^{\Sat})$ has a filtration whose graded pieces are subquotients of $H_c^{4r + 2}(\A_j)$, for $2r + 1 < j \leq h$. By Poincar\'e duality and \cite{BorelSerre1973}, $H_c^{4r + 2}(\A_j)$ vanishes for $j > 4r + 2$. Moreover, $W_0 H_c^{4r + 2}(\A_j)$ vanishes for $2r + 1 < j \leq 4r + 2$ \cite[Theorem~A]{BBCMMW2024}, \cite[Section~7.6]{BCGP2024}. It follows that this kernel contains no nonzero classes of weight zero. In particular, $y_r$ restricts to a nonzero class on $\A_{2r + 1}^{\Sat}$. For $r = 1$, this argument appears in the proof of \cite[Theorem~1.19]{BCGP2024}.
\end{proof}

\subsection{Genus five}

We now show that the mixed Hodge structures on $H_c^{10}(\A_5)$ and $H_c^{12}(\A_5)$ are as predicted in \cite[Conjecture~1.9]{PalPayne2026}. Recall that $E_{3, 5}$ is an extension of $\Q(-3) \oplus \Q(-5)$ by $\Q$ whose pullbacks to the two summands are $E_3$ and $E_5$, respectively. Since $E_3^\vee(-3) \cong E_3$ and $E_5^\vee(-5) \cong E_5$, the mixed Hodge structure $E_{3, 5}^\vee(-5)$ is an extension of $\Q(-5)$ by $\Q \oplus \Q(-2)$ whose pushouts to the two summands are $E_5$ and $E_3(-2)$, respectively. This property characterizes $E_{3, 5}^\vee(-5)$ up to isomorphism, because the automorphisms of $\Q \oplus \Q(-2)$ rescale the two summands independently.

\begin{proposition} \label{prop:Hc10}
There is an isomorphism of mixed Hodge structures
\[
H_c^{10}(\A_5) \cong E_{3, 5}^\vee(-5).
\]
\end{proposition}

\noindent By Poincar\'e duality, $H^{20}(\A_5) \cong E_{3, 5}(-10)$.

\begin{proof}[Proof of Proposition~\ref{prop:Hc10}]
Let $K = H_c^{10}(\A_5)$. By Theorem~\ref{thm:A4} and the known cohomology in genera at most three \cite{LW, Hain2002}, if $g \leq 4$ then $H_c^k(\A_g)$ vanishes for all odd $k$ and $H_c^{10}(\A_g)$ is pure of weight $10$. The spectral sequence \eqref{eq:Satake-ss} for $\A_4^{\Sat}$ then shows that $H^9(\A_4^{\Sat})$ vanishes and $H^{10}(\A_4^{\Sat})$ is pure of weight $10$. Applying excision gives an exact sequence
\[
0 \longrightarrow K \longrightarrow H^{10}(\A_5^{\Sat}) \longrightarrow H^{10}(\A_4^{\Sat}),
\]
and we identify $K$ with its image in $H^{10}(\A_5^{\Sat})$.

Let $R \subset H^{10}(\A_\infty^{\Sat})$ be the preimage of $\Q \cdot \lambda_5$ under restriction to $H^{10}(\A_\infty)$. It is a mixed Hodge substructure of rank three, with
\[
W_0 R = \Q \cdot y_2, \qquad W_4 R = \Q \cdot y_2 \oplus \Q \cdot \lambda_1^2 y_1, \qquad \text{and} \qquad \Gr_{10}^W R \cong \Q(-5).
\]
Since $H^{10}(\A_4^{\Sat})$ is pure of weight $10$, $W_4 R$ restricts to zero on $\A_4^{\Sat}$. The class $\tilde \lambda_5$ also restricts to zero there by Lemma~\ref{lem:boundary}. Together, $W_4 R \otimes \C$ and $\tilde \lambda_5$ span $R \otimes \C$, so restriction to $\A_5^{\Sat}$ gives a morphism of mixed Hodge structures $\rho \colon R \to K$. We also write $\rho$ for its complexification.

By Poincar\'e duality and the weights of $H^{20}(\A_5)$ computed above, $K$ has one-dimensional graded pieces in weights $0$, $4$, and $10$, as does $R$. To prove that $\rho$ is an isomorphism, it suffices to show that the induced map on each graded piece is nonzero.

By Lemma~\ref{lem:weight-zero}, $\rho(y_2)$ and the restriction of $y_1$ to $\A_3^{\Sat}$ are both nonzero. Let
\[
\mu \colon \A_3^{\Sat} \times \A_2^{\Sat} \to \A_5^{\Sat}
\]
be the product morphism. Since $\lambda_1$ and $y_1$ are primitive, the K\"unneth component of $\mu^* \rho(\lambda_1^2 y_1)$ in bidegree $(6, 4)$ is the restriction of $y_1 \otimes \lambda_1^2$. This component is nonzero because $\lambda_1$ is ample on $\A_2^{\Sat}$. Thus $\rho$ is nonzero on the graded pieces of weights $0$ and $4$.

Finally, let $\tau \colon \overline{\A}_{5, \Gamma} \to \A_5^{\Sat}$ be the projection from a smooth projective toroidal compactification of $\A_{5, \Gamma}$. Since $H^{10}(\overline{\A}_{5, \Gamma})$ is pure of weight $10$, the pullback on $K \otimes \C$ factors through $(K/W_4 K) \otimes \C$. By Lemma~\ref{lem:boundary}, $\rho(\tilde \lambda_5)$ is the Goresky--Pardon lift of $\lambda_5$. Its class in the quotient maps to the top Chern class of the canonical extension of the Hodge bundle, which is nonzero by Hirzebruch--Mumford proportionality \cite[Theorem~3.2]{Mumford1977}, \cite[Theorem~1.13]{vdg}. This proves nonvanishing in weight $10$, so $\rho$ is an isomorphism.

It remains to show that $R \cong E_{3, 5}^\vee(-5)$. Since the components $\ch_{2r}$ of the Chern character of the Hodge bundle vanish in rational cohomology for $r \geq 1$, Newton's identities give
\[
\lambda_5 = \tfrac{1}{120} \, \ch_1^5 + \ch_1^2 \, \ch_3 + 24 \, \ch_5
\]
in $H^{10}(\A_\infty)$. The coefficients of $\ch_1^2 \, \ch_3$ and $\ch_5$ are nonzero, so the projections from $R$ to the summands $\lambda_1^2 \cdot P^6$ and $P^{10}$ in \eqref{eq:stable-ten} are surjective, with kernels spanned by $y_2$ and $\lambda_1^2 y_1$, respectively. Thus $R$ is an extension of $\Q(-5)$ by $\Q \oplus \Q(-2)$ whose pushouts to the two summands are $E_5$ and $E_3(-2)$, respectively, and the proposition follows.
\end{proof}

The mixed Hodge structure on $H_c^{10}(\A_5)$ also determines that on $H_c^{12}(\A_5)$.

\begin{proposition} \label{prop:Hc12}
Multiplication by $\lambda_1$ and pullback under the product morphism $\A_3 \times \A_2 \to \A_5$ induce isomorphisms of mixed Hodge structures
\[
\big( H_c^{10}(\A_5) / W_0 H_c^{10}(\A_5) \big) (-1) \xrightarrow{\ \sim \ } H_c^{12}(\A_5) \xrightarrow{\ \sim \ } H_c^6(\A_3) \otimes H_c^6(\A_2).
\]
\end{proposition}

\noindent In particular, $H_c^{12}(\A_5) \cong E_3(-3)$ and, by Poincar\'e duality, $H^{18}(\A_5) \cong E_3(-9)$. The second isomorphism is Poincar\'e dual to the isomorphism from $H^6(\A_3)(-6)$ to $H^{18}(\A_5)$ given by pullback to $\A_3 \times \A_2$ followed by the Gysin map for the product morphism, as in genus four \cite[Proposition~6.2]{PalPayne2026}.

\begin{proof}[Proof of Proposition~\ref{prop:Hc12}]
Write $K = H_c^{10}(\A_5)$ and let $\rho \colon R \to K$ be the isomorphism from the proof of Proposition~\ref{prop:Hc10}. Multiplication by $\lambda_1$ gives a morphism $K(-1) \to H_c^{12}(\A_5)$ of mixed Hodge structures. By Poincar\'e duality, the target has rank two, with weights $6$ and $12$. The morphism vanishes on the line $(W_0 K)(-1)$ of weight $2$, so it induces the first map in the statement. The source $(K/W_0 K)(-1)$ is isomorphic to $E_3(-3)$, and its weight-$6$ line is spanned by the image of $\rho(\lambda_1^2 y_1)$.

The natural map $H_c^*(\A_5) \to H^*(\A_5^{\Sat})$ is a homomorphism of $H^*(\A_5^{\Sat})$-modules. It sends $\lambda_1 \cdot \rho(\lambda_1^2 y_1)$ to the restriction of $\lambda_1^3 y_1$. The component of the coproduct of $\lambda_1^3 y_1$ in bidegree $(6, 6)$ is $y_1 \otimes \lambda_1^3 + \lambda_1^3 \otimes y_1$. On $\A_3^{\Sat} \times \A_2^{\Sat}$ the second term vanishes, since $y_1$ has weight zero and $H^6(\A_2^{\Sat})$ is pure of weight $6$. The first term restricts to a nonzero class by Lemma~\ref{lem:weight-zero} and the ampleness of $\lambda_1$ on the threefold $\A_2^{\Sat}$. The preimage of $\A_5$ in $\A_3^{\Sat} \times \A_2^{\Sat}$ is $\A_3 \times \A_2$, so the product morphism $\A_3 \times \A_2 \to \A_5$ is proper. The second map in the statement is pullback under this morphism followed by projection to the K\"unneth component in bidegree $(6, 6)$, and the nonzero class above is the image of $\lambda_1 \cdot \rho(\lambda_1^2 y_1)$ under this map followed by the natural map to $H^6(\A_3^{\Sat}) \otimes H^6(\A_2^{\Sat})$.

Thus the composition of the two maps in the statement is nonzero on the weight-$6$ line. Since $E_3(-3)$ is a nonsplit extension of $\Q(-6)$ by $\Q(-3)$, this line is its only nonzero proper mixed Hodge substructure. The kernel is therefore zero, as in the proof of \cite[Proposition~6.2]{PalPayne2026}. Both maps are isomorphisms because $H_c^6(\A_3) \otimes H_c^6(\A_2)$ also has rank two \cite[Theorem~1]{Hain2002}.
\end{proof}

\begin{proof}[Proof of Theorem~\ref{thm:A5}]
We have seen that the cohomology of $\A_5$ is tautological except in degrees $15$, $18$, and $20$, and that $H^{15}(\A_5) \cong \Q(-15)$. Thus $H^k(\A_5)$ is a direct sum of copies of $\Q(-k/2)$ for $k \notin \{15, 18, 20\}$, with ranks as stated. Propositions~\ref{prop:Hc10} and \ref{prop:Hc12} and Poincar\'e duality give $H^{20}(\A_5) \cong E_{3, 5}(-10)$ and $H^{18}(\A_5) \cong E_3(-9)$, respectively.
\end{proof}

\bibliographystyle{amsalpha}
\bibliography{reference}
\end{document}